\documentclass[11pt]{article}
\usepackage{fullpage}

\usepackage[utf8]{inputenc}
\usepackage{amsthm,amssymb}
\usepackage{amsmath}
\usepackage{mathtools}
\usepackage{caption,subcaption}
\usepackage{epsfig,graphicx,graphics,color,tikz,tikz-cd}
\usetikzlibrary{fit}
\usepackage [linesnumbered, ruled,vlined]{algorithm2e}
\usetikzlibrary{calc,decorations.pathmorphing,shapes}
\usepackage{tcolorbox}
\usepackage{array,makecell,multirow}
\setcellgapes{4pt}
\usepackage{bbm}
\usepackage{varwidth}
\usepackage{rotating}
\usepackage{booktabs}
\usepackage[mathcal,mathscr]{eucal}
\usepackage{varwidth}
\usepackage{enumerate}
\usepackage[shortlabels]{enumitem}
\usepackage[sort]{cite}
\usepackage{xspace}
\usepackage{bm}
\usepackage{csquotes}
\usepackage{titling}
\usepackage{hyperref}
\definecolor{referenceblue}{RGB}{0,51,102}
\hypersetup{
colorlinks=true,       
linkcolor=blue,        
citecolor=referenceblue,   
filecolor=magenta,     
urlcolor=referenceblue, 
linktoc=all
}

\allowdisplaybreaks[2]
\setlist[enumerate,1]{label=(\roman*),leftmargin=*,itemsep=2pt,topsep=4pt}

\theoremstyle{plain}
\newtheorem{thm}{Theorem}
\newtheorem*{thm*}{Theorem}
\newtheorem{lem}{Lemma}
\newtheorem{conj}{Conjecture}

\newcounter{proofinstance}
\newcounter{proofdepth}
\newtheorem{cl}{Claim}[proofinstance]

\AddToHook{env/proof/begin}{%
  \ifnum\value{proofdepth}=0\relax
    \stepcounter{proofinstance}%
  \fi
  \stepcounter{proofdepth}%
}
\AddToHook{env/proof/end}{\addtocounter{proofdepth}{-1}}
\newtheorem{prop}{Proposition}

\theoremstyle{definition}

\usepackage[noabbrev]{cleveref}

\Crefname{thm}{Theorem}{Theorems}
\Crefname{conj}{Conjecture}{Conjectures}
\Crefname{lem}{Lemma}{Lemmas}
\Crefname{cor}{Corollary}{Corollaries}
\Crefname{cl}{Claim}{Claims}
\Crefname{prop}{Proposition}{Propositions}
\Crefname{rem}{Remark}{Remarks}

\newcommand*{\claimproofname}{Proof of claim.}

\def\final{0}  
\def\iflong{\iffalse}
\ifnum\final=0  
\newcommand{\ynote}[1]{{\color{purple}[{\tiny \textbf{Yuhang:} \bf #1}]\marginpar{\color{purple}*}}}
\else 
\newcommand{\ynote}[1]{}
\fi

\makeatletter
\renewcommand{\paragraph}{%
  \@startsection{paragraph}{4}%
  {\z@}{1.5ex \@plus 1ex \@minus .2ex}{-1em}%
  {\normalfont\normalsize\bfseries}%
}
\makeatother

\newcommand{\bZ}{\mathbb{Z}}

\newcommand{\cA}{\mathcal{A}}
\newcommand{\cB}{\mathcal{B}}

\newcommand{\cF}{\mathcal{F}}

\newcommand{\cH}{\mathcal{H}}
\newcommand{\cI}{\mathcal{I}}

\newcommand{\cX}{\mathcal{X}}
\newcommand{\cY}{\mathcal{Y}}

\newcommand{\one}{\mathbf{1}}
\newcommand{\symdiff}{\mathbin{\triangle}}

\definecolor[named]{Blue}{cmyk}{1,0.1,0,0.1}
\definecolor[named]{Yellow}{cmyk}{0,0.16,1,0}
\definecolor[named]{Orange}{cmyk}{0,0.42,1,0.01}
\definecolor[named]{Red}{cmyk}{0,0.90,0.86,0}
\definecolor[named]{LightBlue}{cmyk}{0.49,0.01,0,0}
\definecolor[named]{Green}{cmyk}{0.20,0,1,0.19}

\SetKwFor{Whileblock}{while}{do}{}
\SetKwBlock{Begin}{}{}
\SetVlineSkip{1.5pt}
\makeatletter
\newcommand{\linkdest}[1]{\Hy@raisedlink{\hypertarget{#1}{}}}
\makeatother

\newlength{\bibitemsep}
\newlength{\bibparskip}
\let\oldthebibliography\thebibliography
\renewcommand\thebibliography[1]{%
\oldthebibliography{#1}%
\setlength{\parskip}{\bibitemsep}%
\setlength{\itemsep}{\bibparskip}%
}

\title{Exchange distance of basis sequences in split matroids\thanks{Supported by NSFC (Nos. 12131013, 12471334).}}

\author{Yuhang Bai$^{a,b}$,\quad Shenggui Zhang$^{a,b,}$\thanks{Corresponding author. E-mail addresses: yhbai@mail.nwpu.edu.cn (Y. Bai), sgzhang@nwpu.edu.cn (S. Zhang).}~\\[2mm]
\small $^{a}$School of Mathematics and Statistics, \\
\small Northwestern Polytechnical University, Xi'an, Shaanxi 710129, China\\
\small $^{b}$Xi'an-Budapest Joint Research Center for Combinatorics, \\
\small Northwestern Polytechnical University, Xi'an, Shaanxi 710129, China}

\date{}

\begin{document}

\maketitle

\begin{abstract}
White~[\textit{Linear Algebra Appl. 31 (1980) 81--91}] conjectured that any two basis sequences of a matroid with the same length and multiset union can be transformed into each other by symmetric exchanges. In this work, we verify White's conjecture for split matroids, extending the basis pair case established by B\'erczi and Schwarcz~[\textit{SIAM J. Discrete Math. 38(1) (2024) 132--147}] and the paving matroid case established by Yu and Yuen~[\textit{arXiv:2510.04163 (2025)}]. More precisely, we prove that any two such basis sequences of length $k\geq2$ in a rank-$r$ split matroid can be transformed into each other by at most $r+3(k-2)(r+1)$ symmetric exchanges. Moreover, an exchange sequence satisfying such a bound can be constructed in polynomial time.

\end{abstract}

\section{Introduction}

Let $M=(E,\cB)$ be a matroid. A \emph{basis sequence} is a sequence $\cX=(X_1,\ldots,X_k)$ of bases of $M$. A symmetric exchange between positions $i$ and $j$ replaces $X_i$ and $X_j$ by $X_i-e+f$ and $X_j-f+e$, respectively, whenever $e\in X_i-X_j$, $f\in X_j-X_i$, and both $X_i-e+f$ and $X_j-f+e$ are bases. Two basis sequences $\cX$ and $\cY$ are \emph{equivalent} if one can be obtained from the other by a composition of symmetric exchanges, and they are \emph{compatible} if $|\{i: e\in X_i, 1\leq i\leq k\}| = |\{i: e\in Y_i, 1\leq i\leq k\}|$ for any element $e \in E$. Compatibility is a necessary condition for equivalence. White~\cite{White1980} conjectured that it is also sufficient.

\begin{conj}[White~\cite{White1980}]\label{conj:white}
Two basis sequences of the same length are equivalent if and only if they are compatible.
\end{conj}

For basis sequences $\cX$ and $\cY$, their \emph{exchange distance} is the minimum length of an exchange sequence from $\cX$ to $\cY$, and is $+\infty$ if no such sequence exists. White's conjecture asks whether compatible basis sequences always have finite exchange distance.  

White's conjecture has received substantial attention not only in combinatorial optimization but also in algebra because of its connection with toric ideals of matroids. It is known for graphic matroids~\cite{Blasiak2008}, matroids of rank at most three~\cite{Kashiwabara2010}, lattice path matroids~\cite{Schweig2011}, sparse paving matroids~\cite{Bonin2013}, strongly base orderable matroids~\cite{LasonMichalek2014}, and linear frame matroids~\cite{McGuinness2020}. For sequences of length two, B\'erczi and Schwarcz~\cite{BercziSchwarcz2024} confirmed the conjecture for split matroids and gave a polynomial-time algorithm that determines a shortest exchange sequence. B\'erczi, M\'atrav\"olgyi, and Schwarcz~\cite{BercziMatravolgyiSchwarcz2026} subsequently proved the pair case for regular matroids and obtained a polynomial upper bound on the exchange distance. For sequences of arbitrary length, Yu and Yuen~\cite{YuYuen2025} proved White's conjecture for paving matroids. Larson~\cite{Larson2026} recently disproved White's conjecture by constructing a binary counterexample for basis sequences of length two.  Nevertheless, it remains natural to determine the matroid classes for which White's conjecture holds. We therefore ask whether compatible basis sequences in split matroids always have finite exchange distance. If the distance is finite, can we give an upper bound on it?

\subsection{Related work}
\label{sec:related}

The White conjecture is closely related to several other conjectures in matroid theory. In what follows, we give an overview of these conjectures and their relationships. 
Finally, we briefly introduce split matroids.  

Gabow~\cite{Gabow1976} conjectured that, for any two bases $A$ and $B$ of a rank $r$ matroid, there are orderings $A=(a_1,\ldots,a_r)$ and $B=(b_1,\ldots,b_r)$ such that $\{a_1,\ldots,a_i,b_{i+1},\ldots,b_r\}$ and $\{b_1,\ldots,b_i,a_{i+1},\ldots,a_r\}$ are bases for every $i\in\{0,\ldots,r\}$. This is called the \emph{sequential symmetric exchange property}. It implies White's conjecture for the basis pairs $(A,B)$ and $(B,A)$. Gabow’s conjecture is known to hold for several important classes of matroids, including matching, strongly base-orderable, graphic, sparse paving, split, and regular matroids; see~\cite{BercziSchwarcz2024,BercziMatravolgyiSchwarcz2026,oki2026generalizingmultipleexchangeproperty} and the references therein. It remains open for arbitrary matroids.

Suppose that the ground set $E$ can be partitioned into two bases. A matroid $M$ is called \emph{equitable} if, for every $Z\subseteq E$, there exists a basis $X$ such that $E-X$ is also a basis and $\left\lfloor\frac{|Z|}{2}\right\rfloor \leq |X\cap Z| \leq \left\lceil\frac{|Z|}{2}\right\rceil$. 
The \emph{equitability conjecture} states that every matroid whose ground set can be partitioned into two bases is equitable. This was first posed in~\cite{FeketeSzabo2011}, see also the website~\cite{EgresOpenEquitability} in the Egres Open collection. The equitability conjecture is implied by both White's and Gabow's conjectures. Akrami, Liu, Raj, and Végh~\cite{AkramiLiuRajVegh2026} recently proved the conjecture in the more general setting of partitions into any number of bases. More recently, B\'erczi, Liu, Reis, and Tarnawski~\cite{BercziLiuReisTarnawski2026} proved a weighted version of matroid equitability and gave a strongly polynomial-time algorithm. 

Split matroids were introduced by Joswig and Schr\"oter~\cite{JoswigSchroter2017} via polyhedral geometry as a generalization of paving matroids. Roughly speaking, a rank-$r$ matroid $M$ is split if the hyperplanes that are used to cut off parts of the matroid base polytope of the rank-$r$ uniform matroid to obtain that of $M$ satisfy a certain compatibility condition.
The class is closed under duality and taking minors.

A useful combinatorial description of split matroids was developed by B{\'e}rczi, Kir{\'a}ly, Schwarcz, Yamaguchi, and Yokoi~\cite{BercziEtAl2022}, building on the hypergraph viewpoint arising from paving matroids. They introduced elementary split matroids, a proper subclass of split matroids that contains every connected split matroid. These matroids admit a description in terms of upper bounds on intersections with a family of hyperedges, and the class is closed under duality, taking minors, and truncation. This hypergraph description plays a central role in our proof.

\subsection{Our results}

We give an upper bound on the exchange distance between compatible basis sequences in split matroids. Our result extends the result of B\'erczi and Schwarcz~\cite{BercziSchwarcz2024} to basis sequences of arbitrary length, and the result of Yu and Yuen~\cite{YuYuen2025} from paving matroids to split matroids.

\begin{thm}\label{thm:main}
Let $M$ be a rank-$r$ split matroid, and let $\cX=(X_1,\ldots,X_k)$ and $\cY=(Y_1,\ldots,Y_k)$ be compatible basis sequences of $M$ of length $k\geq2$. Then there exists an exchange sequence from $\cX$ to $\cY$ of length at most
\[
r+3(k-2)(r+1).
\]
Moreover, such a sequence can be determined in polynomial time.
\end{thm}

The high-level idea of the proof is as follows. Our proof is inspired by the proof of B\'erczi and Schwarcz~\cite{BercziSchwarcz2024} for basis pairs. The main new idea in extending the argument to basis sequences is to replace the second basis by the multiplicity vector of the remaining bases and use matroid partition to characterize which bases can occur in the first position.
The proof has two main ingredients. First, we show that any two bases $A,B$ that can occur in the first position can be joined by at most $|A-B|+1$ single element changes (Lemma~\ref{thm:first-basis-distance}). We then show that each such change can be performed by at most three symmetric exchanges (Lemma~\ref{lem:three-exchanges}). The result for elementary split matroids follows by induction on the length of the basis sequence, and the general case follows from the component structure of split matroids.

The rest of the paper is organized as follows. In Section~\ref{sec:preliminaries}, we recall basic definitions, notation, and some results that we will use in our proofs. In Section~\ref{sec:first-basis}, we characterize the bases that may occur in the first position and show that any two such bases $A$ and $B$ can be connected by at most $|A-B|+1$ single element changes. In Section~\ref{sec:realization}, we show that each such change can be performed by at most three symmetric exchanges in the original basis sequence. In Section~\ref{sec:main-proof}, we prove Theorem~\ref{thm:main}. We conclude the paper in Section~\ref{sec:conclusion}.

\section{Preliminaries}\label{sec:preliminaries}

For a positive integer $k$, we use $[k]\coloneqq \{1,\ldots,k\}$. Given a ground set $E$, for subsets $X,Y\subseteq E$, the difference of $X$ and $Y$ is denoted by $X-Y$. If $Y=\{y\}$, then $X-\{y\}$ and $X\cup\{y\}$ are abbreviated as $X-y$ and $X+y$, respectively.
For $X\subseteq E$, let $\one_X\in\{0,1\}^E$ denote its characteristic vector, with $e$-coordinate $\one_X(e)$.
For $e\in E$, write $\one_e=\one_{\{e\}}$. For $\nu\in\bZ^E$ and $Z\subseteq E$, write $\nu(Z)=\sum_{e\in Z}\nu_e$. 

For basic definitions on matroids, we refer the reader to \cite{Oxley2011}.
A \emph{matroid} $M=(E,\cB)$ consists of a finite \emph{ground set} $E$ and a nonempty family $\cB\subseteq 2^E$ satisfying the \emph{basis exchange axiom}: for any $X,Y\in\cB$ and any $x\in X-Y$, there exists $y\in Y-X$ such that $X-x+y\in\cB$. The elements of $\cB$ are called the \emph{bases} of $M$. We also write $\cB(M)$ for $\cB$. For a positive integer $t$, define $\cB_t(M)=\left\{\one_{X_1}+\cdots+\one_{X_t}: X_1,\ldots,X_t\in\cB \right\}$. Let $X,Y\in\cB$, let $x\in X-Y$, and let $y\in Y-X$. If both $X-x+y$ and $Y-y+x$ belong to $\cB$, then replacing $(X,Y)$ by $(X-x+y,Y-y+x)$ is called a \emph{symmetric exchange}. A set $I\subseteq E$ is \emph{independent} if it is contained in a basis, and is \emph{dependent} otherwise. For $Z\subseteq E$, the \emph{rank} of $Z$ is defined by $r_M(Z)\coloneqq\max\{|I|: I\subseteq Z \text{ and } I \text{ is independent}\}$. The common cardinality of the bases of $M$ is called the \emph{rank} of $M$ and is denoted by $r(M)=r_M(E)$. We write $\cI(M)$ for the family of independent sets of $M$.

Let $M=(E,\cI)$ be a matroid and $E',E''\subseteq E$. The \emph{restriction to} $E'$ and the \emph{deletion of} $E\setminus E'$ result in the same matroid $M|E'=M\setminus(E\setminus E')=(E',\cI')$ with independence family $\cI'=\{I\in\cI\colon I\subseteq E'\}$. The \emph{contraction to} $E''$ and the \emph{contraction of} $E\setminus E''$ result in the same matroid $M. E''=M/(E\setminus E'')=(E'',\cI'')$ where $\cI''=\{I\in\cI\colon I\subseteq E'',I\cup Z\in\cI\text{ for any }Z\in\cI\text{ with }Z\subseteq E\setminus E''\}$. A matroid $N$ that can be obtained from $M$ by a sequence of restrictions and contractions is called a \emph{minor} of $M$. 

Let $\cX=(X_1,\ldots,X_k)$ and $\cY=(Y_1,\ldots,Y_k)$ be basis sequences of $M$. An \emph{exchange sequence} from $\cX$ to $\cY$ is a finite sequence $(\cX^0,\ldots,\cX^m)$ of basis sequences such that $\cX^0=\cX$, $\cX^m=\cY$, and $\cX^j$ is obtained from $\cX^{j-1}$ by a symmetric exchange for every $j\in[m]$. We say that $\cX$ and $\cY$ are \emph{equivalent} if there exists an exchange sequence from $\cX$ to $\cY$. They are \emph{compatible} if $|\{i\in[k]:e\in X_i\}|=|\{i\in[k]:e\in Y_i\}|$ for every $e\in E$.
The \emph{exchange distance} of $\cX$ and $\cY$ is the minimum possible value of $m$, and is $+\infty$ if $\cX$ and $\cY$ are not equivalent.

We use the following structural properties of split matroids due to Joswig and Schr\"oter~\cite[Propositions~15 and~44]{JoswigSchroter2017}.

\begin{prop}[Joswig and Schr\"oter~\cite{JoswigSchroter2017}]\label{prop:split-structure}
\leavevmode
\begin{enumerate}[label=(\alph*)]\itemsep0em
  \item The class of split matroids is closed under taking minors.\label{it:split-structure-minors}
  \item A matroid is split if and only if at most one of its connected components is a non-uniform split matroid and all other components are uniform.\label{it:split-structure-components}
\end{enumerate}
\end{prop}

We use the hypergraph description of elementary split matroids from B\'erczi et al.~\cite{BercziEtAl2022}. Let $E$ be a finite set of size at least $r$, and let $\cH=\{H_1,\ldots,H_m\}$ be a collection of subsets of $E$, and let $r,r_1,\ldots,r_m$ be nonnegative integers satisfying
\begin{align}
|H_i\cap H_j|
&\leq r_i+r_j-r
&&\text{for }1\leq i<j\leq m,
\tag{H1}\label{eq:split-intersection}\\
|E-H_i|+r_i
&\geq r
&&\text{for }i\in[m].\notag
\end{align}
Then
\begin{equation}
\cB(M)=\left\{X\in\binom{E}{r}:|X\cap H_i|\leq r_i\text{ for }i\in[m]\right\}
\label{eq:elementary-split-bases}
\end{equation}
forms the family of bases of a rank-$r$ elementary split matroid, whose rank function is
\[
r_M(Z)=\min\left\{r,|Z|,\min_{i\in[m]}\bigl(|Z-H_i|+r_i\bigr)\right\}.
\]
For a hyperedge $H=H_i$, write $r_H=r_i$.
A set $F\subseteq E$ is called $H_i$-\emph{tight} if $|F\cap H_i|=r_i$.

The following result of B\'erczi et al.~\cite{BercziEtAl2022} relates connected split matroids to elementary split matroids.

\begin{prop}[B\'erczi, Kir\'aly, Schwarcz, Yamaguchi, and Yokoi~\cite{BercziEtAl2022}]
\label{prop:elementary-split-properties}
Every connected split matroid is an elementary split matroid, and the class of elementary split matroids is closed under taking minors.
\end{prop}

We will also use the following properties of tight sets in elementary split matroids.

\begin{lem}[B\'erczi and Schwarcz~\cite{BercziSchwarcz2024}]\label{lem:tight-set}
Let $F\subseteq E$ have size $r$.
\begin{enumerate}[label=(\alph*)]\itemsep0em
\item If $F$ is $H_i$-tight for some $i\in[m]$, then $F$ is a basis of $M$.\label{it:tight-set-basis}
\item If $F$ is both $H_i$-tight and $H_j$-tight for distinct $i,j\in[m]$, then $H_i\cap H_j\subseteq F\subseteq H_i\cup H_j$.\label{it:tight-set-intersections}
\end{enumerate}
\end{lem}

\begin{thm}[B\'erczi and Schwarcz~\cite{BercziSchwarcz2024}]\label{thm:basis-pair}
Let $(X_1,X_2)$ and $(Y_1,Y_2)$ be compatible ordered pairs of bases of a rank-$r$ split matroid $M$. Then there exists an exchange sequence from $(X_1,X_2)$ to $(Y_1,Y_2)$ of length at most
\[
\min\{r,r-|X_1\cap Y_1|+1\}.
\]
Moreover, a shortest exchange sequence can be determined in polynomial time.
\end{thm}

We also need the following matroid partition theorem.

\begin{thm}[Edmonds~\cite{edmonds1964minimum}]\label{thm:matroid-partition}
Let $M$ be a matroid on $E$, let $t$ be a positive integer, and let $\nu\in\bZ_{\geq0}^E$. The multiset containing $\nu_e$ copies of each $e\in E$ can be partitioned into $t$ independent sets of $M$ if and only if $\nu(Z)\leq t\,r_M(Z)$ for every $Z\subseteq E$. Such a partition can be found in polynomial time in the independence oracle model.
\end{thm}

The following theorem will be used for the uniform components of a split matroid.

\begin{thm}\label{lem:uniform-distance}
Let $M$ be a rank-$r$ uniform matroid, and let $\cX$ and $\cY$ be compatible basis sequences of length $k$. Then there exists an exchange sequence from $\cX$ to $\cY$ of length at most $kr$, and such a sequence can be determined in polynomial time.
\end{thm}

\begin{proof}
Let $\cX=(X_1,\ldots,X_k)$ and $\cY=(Y_1,\ldots,Y_k)$.
For $i\in[k]$, let $C_i=X_i-Y_i$ and $D_i=Y_i-X_i$.
Since $\cX$ and $\cY$ are compatible, we have $|\{i\in[k]:e\in C_i\}|=|\{i\in[k]:e\in D_i\}|$ for every $e\in E$. 
Consider the directed bipartite graph on vertex set $[k]\cup E$ in which there is an arc from $i$ to $e$ if $e\in C_i$, and an arc from $e$ to $i$ if $e\in D_i$. 
Since $|C_i|=|D_i|$ for every $i\in[k]$, the indegree and the outdegree of every vertex in $[k]$ are equal. 
The same holds for every vertex in $E$. 
Hence the arc set can be decomposed into directed cycles. 
Write one such cycle as $i_1,e_1,i_2,e_2,\ldots,i_s,e_s,i_1$. 
Then $e_j\in C_{i_j}\cap D_{i_{j+1}}$ for every $j$, where the indices are taken modulo $s$.

We resolve the directed cycles one by one. Consider the above cycle and let $\cA=(A_1,\ldots,A_k)$ be the current basis sequence. Define $\cA'=(A'_1,\ldots,A'_k)$ by $A'_{i_j}=A_{i_j}-e_j+e_{j-1}$ for every $j\in[s]$, where $e_0=e_s$, and $A'_i=A_i$ for all other indices. 
We show by induction on $s$ that $\cA$ can be transformed into $\cA'$ by at most $s-1$ symmetric exchanges. 
If $s=2$, then exchange $e_1$ and $e_2$ between $A_{i_1}$ and $A_{i_2}$. 
Suppose that $s\geq3$. If $e_2\notin A_{i_1}$, then  exchange $e_1$ and $e_2$ between $A_{i_1}$ and $A_{i_2}$. After this exchange, the basis in position $i_2$ is $A'_{i_2}$. Hence it suffices to consider the directed cycle $i_1,e_2,i_3,e_3,\ldots,i_s,e_s,i_1$. 
By the induction hypothesis, there is an exchange sequence of length at most $s-2$ between these two basis sequences.

Suppose now that $e_2\in A_{i_1}$. Since $s\geq3$, we have $e_2\neq e_1,e_s$, and hence $e_2\in A'_{i_1}$. Moreover, $e_2\notin A'_{i_2}$ and $e_1\in A'_{i_2}-A'_{i_1}$. Exchange $e_2$ and $e_1$ between $A'_{i_1}$ and $A'_{i_2}$, and let $\cA''$ denote the new basis sequence. The changes from $\cA$ to $\cA''$ are described by the directed cycle $i_1,e_2,i_3,e_3,\ldots,i_s,e_s,i_1$.  
By the induction hypothesis, there is an exchange sequence of length at most $s-2$ from $\cA$ to $\cA''$. The exchange between $\cA'$ and $\cA''$ can be used in both directions. Hence there is an exchange sequence of length at most $s-1$ from $\cA$ to $\cA'$. 
Since $M$ is uniform, every $r$-element set is a basis.

Let $2s_1,\ldots,2s_q$ be the lengths of the directed cycles. By the above argument, there is an exchange sequence of length at most
\[
\sum_{j=1}^q(s_j-1)
\leq
\sum_{j=1}^q s_j
=
\sum_{i=1}^k |X_i-Y_i|
\leq kr.
\]
The directed cycle decomposition and the exchange sequence can be determined in polynomial time.
\end{proof}

We now give a characterization of the vectors in $\cB_t(M)$ for an elementary split matroid $M$.

\begin{lem}\label{lem:t-base-vectors}
Let $t$ be a positive integer, and let $M$ be a rank-$r$ elementary split matroid defined by hyperedges $H_1,\ldots,H_m$ and integers $r_1,\ldots,r_m$.
The set $\cB_t(M)$ consists exactly of the vectors $\nu\in\bZ_{\geq0}^E$ satisfying $\nu_e\leq t$ for every $e\in E$, $\nu(E)=tr$, and $\nu(H_i)\leq tr_i$ for every $i\in[m]$.
\end{lem}

\begin{proof}
If $\nu\in\cB_t(M)$, then all the conditions in the statement follow directly from the definition of $\cB_t(M)$ and \eqref{eq:elementary-split-bases}.
Conversely, let $\nu\in\bZ_{\geq0}^E$ satisfy these conditions. For every $Z\subseteq E$, we have $\nu(Z)\leq tr$ and $\nu(Z)\leq t|Z|$, then  $\nu(Z)\leq \nu(Z-H_i)+\nu(H_i)\leq t|Z-H_i|+tr_i$ for each $i\in[m]$.
Therefore we have $\nu(Z)\leq t\,r_M(Z)$ for every $Z\subseteq E$. By Theorem~\ref{thm:matroid-partition}, there exist independent sets $I_1,\ldots,I_t$ of $M$ such that $\nu=\one_{I_1}+\cdots+\one_{I_t}$. Since $\sum_{j=1}^t|I_j|=\nu(E)=tr$ and $|I_j|\leq r$ for every $j\in[t]$, we have $|I_j|=r$ for every $j\in[t]$. Hence $I_1,\ldots,I_t$ are bases of $M$, and therefore $\nu\in\cB_t(M)$.
\end{proof}

\section{Reconfiguration of the first basis}\label{sec:first-basis}

Throughout this section, fix a positive integer $t$, let $M=(E,\cB)$ be an elementary split matroid with hypergraph representation $\cH=\{H_1,\ldots,H_m\}$ and associated integers $r,r_1,\ldots,r_m$. 
Let $\mu\in\cB_{t+1}(M)$. Let $E^\bullet=\{e\in E:\mu_e=t+1\}$ and $E^\circ=\{e\in E:\mu_e=0\}$.
By Proposition~\ref{prop:elementary-split-properties}, $M/E^\bullet\setminus E^\circ$ is an elementary split matroid.
Therefore, we may assume that $E^\bullet=E^\circ=\varnothing$, equivalently, $1\leq\mu_e\leq t$ for every $e\in E$.

Define
\[
\cF_t(M,\mu) =
\{A\in\cB(M):\mu-\one_A\in\cB_t(M)\}.
\]
Thus $A\in\cF_t(M,\mu)$ if and only if $\mu=\one_A+\one_{X_1}+\cdots+\one_{X_t}$ for some bases $X_1,\ldots,X_t$ of $M$.

For $i\in[m]$, let $\ell_i=\mu(H_i)-tr_i$. For every $A\in\binom{E}{r}$, we have $0\leq\mu_e-\one_A(e)\leq t$ for every $e\in E$, and $(\mu-\one_A)(E)=tr$. Hence by Lemma~\ref{lem:t-base-vectors} and \eqref{eq:elementary-split-bases}, we have
\[
\cF_t(M,\mu)
=
\left\{
A\in\binom{E}{r}:
\ell_i\leq |A\cap H_i|\leq r_i
\text{ for every }i\in[m]
\right\}.
\]
For a hyperedge $H=H_i$, write $\ell_H=\ell_i$. 

\subsection{Tightness of the hyperedge inequalities}

The following lemmas give the structure of vectors in $\cB_t(M)$ that are tight for some hyperedge.

\begin{lem}\label{lem:tight-vector}
Let $\nu\in\bZ^E$ satisfy $0\leq \nu_e\leq t$ for $e\in E$ and $\nu(E)=tr$.
If $\nu(H_i)=tr_i$ for some $i$, then $\nu(H_j)\leq tr_j$ for every $j\in[m]$. If $\nu(H_i)=tr_i$ and $\nu(H_j)=tr_j$ for distinct $i,j$, then $\nu_e=t$ for $e\in H_i\cap H_j$ and $\nu_e=0$ for $e\notin H_i\cup H_j$.
\end{lem}

\begin{proof}
Fix $j\neq i$. Since $\nu(E)=tr$ and $0\leq \nu_e\leq t$ for every $e\in E$, we have $\nu(H_i\cup H_j)\leq tr$ and $\nu(H_i\cap H_j)\leq t|H_i\cap H_j|$. Hence, using $\nu(H_i)=tr_i$ and \eqref{eq:split-intersection},
\[
\begin{aligned}
\nu(H_j)
&=\nu(H_i\cup H_j)+\nu(H_i\cap H_j)-\nu(H_i)\\
&\leq tr+t|H_i\cap H_j|-tr_i\\
&\leq tr_j.
\end{aligned}
\]

Suppose now that $\nu(H_j)=tr_j$. Then equality holds in the above inequalities. In particular, $\nu(H_i\cup H_j)=tr$.
Since $\nu(E)=tr$ and $\nu_e\geq0$ for every $e\in E$, it follows that $\nu_e=0$ for every $e\notin H_i\cup H_j$. By the same argument, we have $\nu(H_i\cap H_j)=t|H_i\cap H_j|$.
Since $\nu_e\leq t$ for every $e\in E$, we obtain $\nu_e=t$ for every $e\in H_i\cap H_j$. This completes the proof of the lemma.
\end{proof}

\begin{lem}\label{lem:unique-vector-violation}
Let $\nu\in\bZ^E$ satisfy $0\leq \nu_e\leq t$ for every $e\in E$ and $\nu(E)=tr$.
Then there is at most one hyperedge $H_i$ for which $\nu(H_i)>tr_i$.
\end{lem}

\begin{proof}
Suppose that there are two distinct hyperedges $H_i,H_j$ that satisfy $\nu(H_i)\geq tr_i+1$ and $\nu(H_j)\geq tr_j+1$.
Then
\[
\begin{aligned}
tr
&\geq \nu(H_i\cup H_j)\\
&=\nu(H_i)+\nu(H_j)-\nu(H_i\cap H_j)\\
&\geq tr_i+1+tr_j+1-t|H_i\cap H_j|\\
&\geq tr_i+tr_j+2-t(r_i+r_j-r)\\
&=tr+2,
\end{aligned}
\]
a contradiction. This proves the lemma.
\end{proof}

\subsection{A bound on the exchange distance}

\begin{lem}\label{thm:first-basis-distance}
Let $A,B\in\cF_t(M,\mu)$ and let $d=|A-B|$. Then there are $A=A^0,A^1,\ldots,A^q=B$ in $\cF_t(M,\mu)$ such that $|A^{j-1}\symdiff A^j|=2$ for every $j\in[q]$ and $q\leq d+1$. Moreover, such a sequence can be determined in polynomial time using an independence oracle for $M$.
\end{lem}

\begin{proof}
We prove the lemma by induction on $d$. The case $d=0$ is immediate. Assume from now on that $d\geq1$ and the lemma holds for $d-1$.

If there exist $a\in A-B$ and $b\in B-A$ such that $A-a+b\in\cF_t(M,\mu)$, then the result follows from the induction hypothesis applied to $A-a+b$ and $B$. We may assume that $A-a+b\notin\cF_t(M,\mu)$ for every $a\in A-B$ and $b\in B-A$. Let $\nu=\mu-\one_A$.
For $a\in A-B$, $b\in B-A$, and $g\in E$, we have $0\leq (\nu+\one_a-\one_b)_g\leq t$. Hence, if $\nu+\one_a-\one_b$ does not belong to $\cB_t(M)$, then there is a hyperedge $L$ such that $(\nu+\one_a-\one_b)(L)>tr_L$ by Lemma~\ref{lem:t-base-vectors}.

Fix $a\in A-B$. If $A-a+b$ is not a basis for some $b\in B-A$, then there is a unique hyperedge $U$ such that $A$ is $U$-tight, $a\notin U$, and $b\in U$. This hyperedge depends only on $a$. Indeed, if distinct hyperedges $U$ and $U'$ arise from two choices $b,b'\in B-A$, then $a\in A-(U\cup U')$, contradicting Lemma~\ref{lem:tight-set}\ref{it:tight-set-intersections}. Denote this hyperedge by $U(a)$.

For every hyperedge $U$ with $U=U(a)$ for some $a\in A-B$, let $A_U=\{a\in A-B:U(a)=U\}$ and $B_U=(B-A)\cap U$.
Let $A_0=\{a\in A-B:A-a+b\in\cB(M)\text{ for every }b\in B-A\}$ and $B_0=\varnothing$. Then $A-B$ is the disjoint union of $A_0$ and the sets $A_U$, where $U$ ranges over the hyperedges that occur as $U(a)$ for some $a\in A-B$. Let $\mathcal A$ denote this partition of $A-B$, where empty parts are omitted. For $a\in A_U$, we have $B_U=\{b\in B-A:A-a+b\notin\cB(M)\}$.
The nonempty sets $B_U$ are pairwise disjoint. Indeed, if $b\in B_U\cap B_{U'}$ for distinct $U$ and $U'$, then $b\in(U\cap U')-A$, contradicting Lemma~\ref{lem:tight-set}\ref{it:tight-set-intersections}. 

Fix $a\in A-B$. If $\nu+\one_a-\one_b\notin\cB_t(M)$ for some $b\in B-A$, then by Lemmas~\ref{lem:t-base-vectors} and~\ref{lem:unique-vector-violation}, we have a unique hyperedge $L$ such that $\nu(L)=tr_L$, $a\in L$, and $b\notin L$. This hyperedge depends only on $a$. Indeed, if distinct hyperedges $L$ and $L'$ arise from two choices $b,b'\in B-A$, then $a\in L\cap L'$. We have $\nu_a=t$ by Lemma~\ref{lem:tight-vector}, contradicting $\nu_a=\mu_a-1\leq t-1$. Denote this hyperedge by $L(a)$.

For every hyperedge $L$ with $L = L(a)$ for some $a\in A-B$, let $A'_L=\{a\in A-B:L(a)=L\}$ and $B'_L=(B-A)-L$.
Let $A'_0=\{a\in A-B:\nu+\one_a-\one_b\in\cB_t(M)\text{ for every }b\in B-A\}$ and $B'_0=\varnothing$. Then $A-B$ is the disjoint union of $A'_0$ and the sets $A'_L$, where $L$ ranges over the hyperedges that occur as $L(a)$ for some $a\in A-B$. Let $\mathcal A'$ denote this partition of $A-B$, where empty parts are omitted. 
For $a\in A'_L$, we have $B'_L=\{b\in B-A:\nu+\one_a-\one_b\notin\cB_t(M)\}$. 
The nonempty sets $B'_L$ are pairwise disjoint. Indeed, if $b\in B'_L\cap B'_{L'}$ for distinct $L$ and $L'$, then $b\notin L\cup L'$. Since $\nu(L)=tr_L$ and $\nu(L')=tr_{L'}$, together with Lemma~\ref{lem:tight-vector}, we get $\nu_b=0$. On the other hand, $b\in B-A$ and $\mu_b\geq1$ imply $\nu_b=\mu_b\geq1$, a contradiction.  

\begin{cl}\label{cl:two-obstructions}
There exist distinct hyperedges $U_1,U_2,L_1,L_2$ and partitions $A-B=A_1\cup A_2$ and $B-A=B_1\cup B_2$ such that
\[
\begin{aligned}
A_1&\subseteq (U_2\cap L_1)-(U_1\cup L_2),\\
A_2&\subseteq (U_1\cap L_2)-(U_2\cup L_1),\\
B_1&\subseteq (U_1\cap L_1)-(U_2\cup L_2),\\
B_2&\subseteq (U_2\cap L_2)-(U_1\cup L_1),
\end{aligned}
\]
and $|A_1|=|A_2|=|B_1|=|B_2|$.
Moreover, $A$ and $B$ are $U_1$-tight and $U_2$-tight, and $\nu(L_i)=(\mu-\one_B)(L_i)=tr_{L_i}$ for $i=1,2$.
\end{cl}

\begin{proof}
In the proof of this claim, $U,U'$ range over the hyperedges $U(a)$ with $a\in(A-B)-A_0$, and $L,L'$ range over the hyperedges $L(a)$ with $a\in(A-B)-A'_0$.

We first show that $B_U\neq B-A$ and $B'_L\neq B-A$. Suppose that $B'_L=B-A$. Since $(B-A)\cap L=\varnothing$ and $A'_L\subseteq (A-B)\cap L$ is nonempty, we have $|B\cap L|<|A\cap L|=\ell_L$, contradicting $B\in\cF_t(M,\mu)$. 
Now suppose that $B_U=B-A$. Since $A_U\subseteq (A-B)-U$ is nonempty, $(A-B)-U$ is nonempty. As $A$ is $U$-tight and $B_U=(B-A)\cap U=B-A$, we have
\[
|B\cap U|=|A\cap U|-|(A-B)\cap U|+|(B-A)\cap U|=r_U-|(A-B)\cap U|+|B-A|
=r_U+|(A-B)-U|>r_U,
\]
contradicting the fact that $B$ is a basis.

We next show that $A_0=A'_0=\varnothing$. Recall that $|B-A|=d\geq1$. If $a\in A_0$, then $A-a+b$ is a basis and $\nu+\one_a-\one_b\notin\cB_t(M)$ for every $b\in B-A$. Thus $L(a)$ is defined and $B'_{L(a)}=B-A$, a contradiction. Similarly, if $a\in A'_0$, then $\nu+\one_a-\one_b\in\cB_t(M)$ and $A-a+b$ is not a basis for every $b\in B-A$. Thus $U(a)$ is defined and $B_{U(a)}=B-A$, again a contradiction. Hence $A_0=A'_0=\varnothing$.

Fix $U,L$ such that $A_U\cap A'_L\neq\varnothing$, and choose $a\in A_U\cap A'_L$. Since there is no $b\in B-A$ such that both $A-a+b\in\cB(M)$ and $\nu+\one_a-\one_b\in\cB_t(M)$, every $b\in B-A$ belongs to at least one of $B_U,B'_L$. Therefore, $B_U\cup B'_L=B-A$. 
Suppose that $A_U$ intersects both $A'_L$ and $A'_{L'}$, where $L\neq L'$. Then
\[
(B-A)-B_U\subseteq B'_L\cap B'_{L'}=\varnothing,
\]
contradicting $B_U\neq B-A$. Similarly, if $A'_L$ intersects both $A_U$ and $A_{U'}$, where $U\neq U'$, then
\[
(B-A)-B'_L\subseteq B_U\cap B_{U'}=\varnothing,
\]
contradicting $B'_L\neq B-A$. 
Since $\mathcal A$ and $\mathcal A'$ are partitions of $A-B$, every block of one partition intersects at least one block of the other. 
Hence each block of either partition intersects exactly one block of the other.
Furthermore, if $A_U\cap A'_L\neq\varnothing$, then $A_U=A'_L$. Therefore we have $\mathcal A = \mathcal A'$. 

Suppose that there are two distinct blocks in $\mathcal A=\mathcal A'$, say $A_U=A'_L$ and $A_{U'}=A'_{L'}$, where $U\neq U'$ and $L\neq L'$. 
Since $B_U\cup B'_L=B-A$ and $B_{U'}\cup B'_{L'}=B-A$, we have
\[
(B-A)-(B_U\cup B_{U'})
\subseteq B'_L\cap B'_{L'}=\varnothing.
\]
Hence $B-A=B_U\cup B_{U'}$. Each $B_U$ is nonempty by the definition of $U(a)$, and the sets $B_U$ are pairwise disjoint. If there were a third block $A_{U''}=A'_{L''}$, then $B_{U''}\neq\varnothing$ and $B_{U''}\cap(B_U\cup B_{U'})=B_{U''}\cap(B-A)=\varnothing$, a contradiction.
Hence there are at most two blocks in $\mathcal A=\mathcal A'$. 

Suppose that $\mathcal A=\mathcal A'$ consists of a single block.
Then $A-B=A_U=A'_L$ for some hyperedges $U$ and $L$.
Since $B'_L\neq B-A$ and $B_U\cup B'_L=B-A$, we have $B_U\neq\varnothing$. Moreover, $A_U\subseteq (A-B)-U$, so $(A-B)\cap U=\varnothing$. As $A$ is $U$-tight, it follows that
\[
|B\cap U|
=|A\cap U|+|B_U|
=r_U+|B_U|
>r_U,
\]
a contradiction.

It follows that there are exactly two blocks in $\mathcal A=\mathcal A'$. Write these blocks as $A_i=A_{U_i}=A'_{L_i}$ for $i=1,2$, where $U_1\neq U_2$ and $L_1\neq L_2$, and let $B_i=B_{U_i}$. Then $\mathcal A=\mathcal A'=\{A_1,A_2\}$, $B-A=B_1\cup B_2$, and $B_1\cap B_2=\varnothing$. 

Since $B_1\cup B'_{L_1}=B-A$ and $B_1\cap B_2=\varnothing$, we have $B_2\subseteq B'_{L_1}$. Conversely, $B_2\cup B'_{L_2}=B-A$ and $B'_{L_1}\cap B'_{L_2}=\varnothing$ imply $B'_{L_1}\subseteq B_2$. Similarly, $B_1\subseteq B'_{L_2}$ and $B'_{L_2}\subseteq B_1$. Therefore, $B'_{L_1}=B_2$ and $ B'_{L_2}=B_1$.

We now verify the asserted inclusions. Since $A_1\subseteq A-U_1$ and $A$ is both $U_1$-tight and $U_2$-tight, by Lemma~\ref{lem:tight-set}\ref{it:tight-set-intersections}, we get $A_1\subseteq U_2-U_1$ and $A_2\subseteq U_1-U_2$. Similarly, by $B_1\subseteq U_1-A$ and $U_1\cap U_2\subseteq A$, we obtain $B_1\subseteq U_1-U_2$ and $B_2\subseteq U_2-U_1$. By definition, $A_i\subseteq L_i$ for $i=1,2$. Since $\nu_a\leq t-1$ for $a\in A-B$ and $\nu(L_i)=tr_{L_i}$ for $i=1,2$, by Lemma~\ref{lem:tight-vector}, we have $A_1\subseteq L_1-L_2$ and $A_2\subseteq L_2-L_1$. Finally, $B'_{L_2}=B_1$ and $B'_{L_1}=B_2$ show that $B_1\cap L_2=B_2\cap L_1=\varnothing$. Since $\nu_b=\mu_b\geq1$ for $b\in B-A$, and Lemma~\ref{lem:tight-vector} implies $\nu_b=0$ for every $b\in E - (L_1\cup L_2)$, we obtain $B_1\subseteq L_1-L_2$ and $B_2\subseteq L_2-L_1$. Therefore, we have that $U_1,U_2,L_1,L_2$ are pairwise distinct.

Since $A$ is $U_1$-tight and $U_2$-tight, we have $|B\cap U_1|=r_{U_1}-\lvert A_2\rvert+\lvert B_1\rvert$ and $|B\cap U_2|=r_{U_2}-\lvert A_1\rvert+\lvert B_2\rvert$.
By $B\in\cF_t(M,\mu)$, it follows that $\lvert B_1\rvert\leq \lvert A_2\rvert$ and $\lvert B_2\rvert\leq \lvert A_1\rvert$.

Similarly, $\nu(L_i)=tr_{L_i}$ implies $|A\cap L_i|=\ell_{L_i}$ for $i=1,2$, and hence $|B\cap L_1|=\ell_{L_1}-\lvert A_1\rvert+\lvert B_1\rvert$ and $|B\cap L_2|=\ell_{L_2}-\lvert A_2\rvert+\lvert B_2\rvert$.
Since $B\in\cF_t(M,\mu)$, we obtain $\lvert B_1\rvert\geq \lvert A_1\rvert$ and $\lvert B_2\rvert\geq \lvert A_2\rvert$. Therefore
\[
\lvert A_1\rvert\leq \lvert B_1\rvert\leq \lvert A_2\rvert\leq \lvert B_2\rvert\leq \lvert A_1\rvert,
\]
and consequently $\lvert A_1\rvert=\lvert A_2\rvert=\lvert B_1\rvert=\lvert B_2\rvert$.
By construction, $A$ is $U_i$-tight and $\nu(L_i)=tr_{L_i}$ for $i=1,2$. Furthermore, $B$ is $U_i$-tight and $(\mu-\one_B)(L_i)=tr_{L_i}$ for $i=1,2$.
\end{proof}

By Claim~\ref{cl:two-obstructions}, we may assume that $|A_1|=|A_2|=|B_1|=|B_2|=s$ and $d=2s$.

\begin{cl}\label{cl:detour-element}
After possibly interchanging the subscripts $1$ and $2$ in $U_i,L_i,A_i,B_i$ simultaneously, at least one of the following holds:
\begin{enumerate}[label=(\alph*)]\itemsep0em
\item there exists $p\in A\cap B$ contained in $U_1-(U_2\cup L_1\cup L_2)$, $(U_1\cap U_2)-(L_1\cup L_2)$, or $(U_1\cap U_2\cap L_1)-L_2$;\label{it:detour-element-inside}

\item there exists $p\in E-(A\cup B)$ with $\mu_p>0$ contained in $L_1-(U_1\cup U_2\cup L_2)$, $(L_1\cap L_2)-(U_1\cup U_2)$, or $(U_1\cap L_1\cap L_2)-U_2$.\label{it:detour-element-outside}
\end{enumerate}
\end{cl}

\begin{proof}
Suppose, to the contrary, that neither \ref{it:detour-element-inside} nor \ref{it:detour-element-outside} holds for both choices of labeling.
Since $A$ and $B$ are both $U_1$-tight and $U_2$-tight, by Lemma~\ref{lem:tight-set}\ref{it:tight-set-intersections}, we get $A\cap B\subseteq U_1\cup U_2$. The equalities $\nu(L_i)=tr_{L_i}$ for $i=1,2$ and Lemma~\ref{lem:tight-vector} imply $(A\cap B)\cap L_1\cap L_2=\varnothing$. Thus, as \ref{it:detour-element-inside} does not hold, each element of $A\cap B$ is in exactly one of $U_1,U_2$ and exactly one of $L_1,L_2$. By Claim~\ref{cl:two-obstructions}, every element of $A-B$ also belongs to exactly one of $U_1,U_2$ and exactly one of $L_1,L_2$. Thus
\begin{equation}
A\subseteq L_1\cup L_2.
\label{eq:A-in-lower-union}
\end{equation}

We show that $L_1\cap L_2=\varnothing$. Suppose that $p\in L_1\cap L_2$. By Lemma~\ref{lem:tight-vector}, $\nu_p=(\mu-\one_B)_p=t$.
Since $1\leq\mu_p\leq t$, it follows that $p\notin A\cup B$ and $\mu_p=t>0$. Moreover, Lemma~\ref{lem:tight-set}\ref{it:tight-set-intersections} implies $U_1\cap U_2\subseteq A$, and hence $p\notin U_1\cap U_2$. Thus either $p\notin U_1\cup U_2$, or, by symmetry, $p\in U_1-U_2$. In either case, $p$ satisfies \ref{it:detour-element-outside}, a contradiction.

Since $L_1\cap L_2=\varnothing$ and $\nu(L_i)=tr_{L_i}$ for $i=1,2$, we have $t(r_{L_1}+r_{L_2})=\nu(L_1)+\nu(L_2)\leq \nu(E)=tr$.
Condition~\eqref{eq:split-intersection} implies $r_{L_1}+r_{L_2}\geq r$, and hence $r_{L_1}+r_{L_2}=r$. Equation~\eqref{eq:A-in-lower-union} implies that $A$ is both $L_1$-tight and $L_2$-tight. Take $a\in A_1$. By Claim~\ref{cl:two-obstructions}, $a\notin U_1\cup L_2$. This contradicts $A\subseteq U_1\cup L_2$. 
\end{proof}

Write $A_i=\{a_{i,1},\ldots,a_{i,s}\}$ and $B_i=\{b_{i,1},\ldots,b_{i,s}\}$ for $i=1,2$. In each case below, we start from $A$ and perform the changes in the order described.

Suppose first that $p\in A\cap B$ and $p\in U_1-(L_1\cup L_2)$, which covers the first two cases in \ref{it:detour-element-inside} of Claim~\ref{cl:detour-element}, then replace $p$ by $b_{1,1}$. For $1\leq j<s$, replace $a_{1,j}$ by $b_{2,j}$ and then $a_{2,j}$ by $b_{1,j+1}$ in the current set. Finally, replace $a_{1,s}$ by $b_{2,s}$ and then $a_{2,s}$ by $p$. 

If $p\in (A\cap B)\cap(U_1\cap U_2\cap L_1)-L_2$, then replace $p$ by $b_{1,1}$. For $1\leq j<s$, replace $a_{2,j}$ by $b_{2,j}$ and then $a_{1,j}$ by $b_{1,j+1}$ in the current set. Finally, replace $a_{2,s}$ by $b_{2,s}$ and then $a_{1,s}$ by $p$. 

Now suppose that $p\in E-(A\cup B)$ and $\mu_p>0$. If $p\in L_1-(U_1\cup U_2\cup L_2)$, then replace $a_{1,1}$ by $p$. For $1\leq j<s$, replace $a_{2,j}$ by $b_{2,j}$ and then $a_{1,j+1}$ by $b_{1,j}$ in the current set. Finally, replace $a_{2,s}$ by $b_{2,s}$ and then $p$ by $b_{1,s}$.

If $p\in (L_1\cap L_2)-(U_1\cup U_2)$, then replace $a_{1,1}$ by $p$. For $1\leq j<s$, replace $a_{2,j}$ by $b_{1,j}$ and then $a_{1,j+1}$ by $b_{2,j}$ in the current set. Finally, replace $a_{2,s}$ by $b_{1,s}$ and then $p$ by $b_{2,s}$.

If $p\in (U_1\cap L_1\cap L_2)-U_2$, then replace $a_{2,1}$ by $p$. For $1\leq j<s$, replace $a_{1,j}$ by $b_{2,j}$ and then $a_{2,j+1}$ by $b_{1,j}$ in the current set. Finally, replace $a_{1,s}$ by $b_{2,s}$ and then $p$ by $b_{1,s}$.

In each case, the resulting set is $B$, and the number of changes is $1+2(s-1)+2=2s+1=d+1$. 
It remains to check that every set obtained during the above constructions belongs to $\cF_t(M,\mu)$. For $j=0,\ldots,d+1$, let $A^{(j)}$ be the set obtained after the first $j$ changes. By Claim~\ref{cl:two-obstructions}, we have $A_1,B_2\subseteq U_2-U_1$ and $A_2,B_1\subseteq U_1-U_2$.
Together with the choice of $p$, we get that $|A^{(j)} \cap U_i|\leq r_{U_i}$ for $i=1,2$, with equality for at least one index. Hence $A^{(j)}$ is $U_i$-tight for some $i$. By Lemma~\ref{lem:tight-set}\ref{it:tight-set-basis}, $A^{(j)}$ is a basis of $M$. 
Similarly, $|A^{(j)}\cap L_i|\geq\ell_{L_i}$ for $i=1,2$, with equality for at least one index. Thus $(\mu-\one_{A^{(j)}})(L_i)=tr_{L_i}$ for some $i\in\{1,2\}$. By Lemma~\ref{lem:tight-vector}, we have $(\mu-\one_{A^{(j)}})(H_{j'})\leq tr_{j'}$ for every $j'\in[m]$. Since $1\leq\mu_e\leq t$ for every $e\in E$, we have $0\leq\mu_e-\one_{A^{(j)}}(e)\leq t$. By Lemma~\ref{lem:t-base-vectors}, we have $\mu-\one_{A^{(j)}}\in\cB_t(M)$, and hence $A^{(j)}\in\cF_t(M,\mu)$. 

We can decide whether a given set belongs to $\cF_t(M,\mu)$ using an independence oracle and the matroid partition algorithm in polynomial time. For every $a\in A-B$ and $b\in B-A$, we first check whether $A-a+b\in\cF_t(M,\mu)$. If there exist such $a$ and $b$, then we replace $A$ by $A-a+b$ and repeat. 
Otherwise, for every $a\in A-B$ and $b\in B-A$, we check whether $A-a+b$ is a basis of $M$ and whether $\mu-\one_{A-a+b}$ belongs to $\cB_t(M)$. The two partitions of $A-B$ appearing in the proof of Claim~\ref{cl:two-obstructions} are therefore determined, and so are the sets $A_1,A_2,B_1,B_2$. We then consider every choice of $p\in(A\cap B)\cup(E-(A\cup B))$ and check whether the corresponding sequence described above is valid. By Claim~\ref{cl:detour-element}, one of the elements $p$ considered above satisfies the required conditions, and the corresponding sequence transforms $A$ into $B$. Hence such a sequence can be found in polynomial time.
\end{proof}

\section{From single element changes to symmetric exchanges}\label{sec:realization}

We first give a lemma that allows us to exchange elements between two bases of an elementary split matroid when one basis is tight for a hyperedge and the other is not tight.

\begin{lem}\label{lem:tight-slack-exchange}
Let $M$ be a rank-$r$ elementary split matroid defined by hyperedges $H_1,\ldots,H_m$ and integers $r_1,\ldots,r_m$. Let $A$ and $B$ be bases of $M$, and let $H$ be one of the defining hyperedges. If $A$ is $H$-tight and $B$ is not $H$-tight, then there exist $a\in(A-B)\cap H$ and $b\in(B-A)-H$ such that $A-a+b$ and $B-b+a$ are bases of $M$.
\end{lem}

\begin{proof}
Let $\sigma=r_H-|B\cap H|>0$.
Let $A^H=(A-B)\cap H$, $A^{\bar H}=(A-B)-H$, $B^H=(B-A)\cap H$, and $B^{\bar H}=(B-A)-H$. Then $|A^H|=|B^H|+\sigma$ and $|B^{\bar H}|=|A^{\bar H}|+\sigma$.
Suppose, to the contrary, that there do not exist $a\in A^H$ and $b\in B^{\bar H}$ such that both $A-a+b$ and $B-b+a$ are bases of $M$.

Fix $a\in A^H$. If $A-a+b$ is not a basis for some $b\in B^{\bar H}$, then there is a unique hyperedge $U\neq H$ such that $A$ is $U$-tight, $a\notin U$, and $b\in U$.
This hyperedge depends only on $a$.
Indeed, if distinct hyperedges $U$ and $U'$ arise from two choices $b,b'\in B^{\bar H}$, then $a\in A-(U\cup U')$, contradicting Lemma~\ref{lem:tight-set}\ref{it:tight-set-intersections}.
Denote this hyperedge by $U(a)$. For every hyperedge $U$ with $U = U(a)$ for some $a\in A^H$, let $A_U=\{a\in A^H:U(a)=U\}$ and $B_U=B^{\bar H}\cap U$. Let $A_0=\{a\in A^H:A-a+b\in\cB(M)\text{ for every }b\in B^{\bar H}\}$. For $a\in A_U$, the set of $b\in B^{\bar H}$ for which $A-a+b$ is not a basis is exactly $B_U$.

The sets $B_U$, where $U$ ranges over the hyperedges that occur as $U(a)$ for some $a\in A^H$, are nonempty and pairwise disjoint.
Indeed, if $b\in B_U\cap B_{U'}$ for distinct such hyperedges $U$ and $U'$, then $b\in(U\cap U')-A$, contradicting Lemma~\ref{lem:tight-set}\ref{it:tight-set-intersections}. Since $A$ is both $H$-tight and $U$-tight, Lemma~\ref{lem:tight-set}\ref{it:tight-set-intersections} implies $H\cap U\subseteq A\subseteq H\cup U$. Therefore, $A^{\bar H}\subseteq U$ and $B^H\cap U=\varnothing$. Since $|B\cap U|\leq r_U$, we have $|B_U|\leq |A^H\cap U|+|A^{\bar H}|$. As $A_U\subseteq A^H-U$, it follows that $$|A_U|+|B_U|\leq |A^H|+|A^{\bar H}|.$$

If $B-b+a$ is not a basis, then there is a unique hyperedge $L\neq H$ such that $B$ is $L$-tight, $a\in L$, and $b\notin L$.
This hyperedge depends only on $a$.
Indeed, if distinct hyperedges $L$ and $L'$ arise from two choices $b,b'\in B^{\bar H}$, then $a\in(L\cap L')-B$, contradicting Lemma~\ref{lem:tight-set}\ref{it:tight-set-intersections}.
Denote this hyperedge by $L(a)$. For every hyperedge $L$ with $L(a)=L$ for some $a\in A^H$, let $A'_L=\{a\in A^H:L(a)=L\}$ and $B'_L=B^{\bar H}-L$. Let $A'_0=\{a\in A^H:B-b+a\in\cB(M)\text{ for every }b\in B^{\bar H}\}$. For $a\in A'_L$, the set of $b\in B^{\bar H}$ for which $B-b+a$ is not a basis is exactly $B'_L$.
The nonempty $B'_L$ are pairwise disjoint, since an element of $B'_L\cap B'_{L'}$ would lie in $B-(L\cup L')$. Moreover, $A'_L\subseteq(H-B)\cap L$ and $B'_L\subseteq(B-H)-L$.
Using \eqref{eq:split-intersection}, we have
\[
\begin{aligned}
|(H-B)\cap L|+|(B-H)-L|
&=|H\cap L|+r-|B\cap H|-|B\cap L|\\
&=|H\cap L|+r-(r_H-\sigma)-r_L\\
&\leq\sigma.
\end{aligned}
\]
Therefore, we obtain $$|A'_L|+|B'_L|\leq\sigma.$$

Let $\mathcal A$ be the partition of $A^H$ consisting of the nonempty sets among $A_0$ and the sets $A_U$.
Similarly, let $\mathcal A'$ be the partition of $A^H$ consisting of the nonempty sets among $A'_0$ and the sets $A'_L$.
In the remainder of this proof, $U,U'$ range over the hyperedges $U(a)$ with $a\in A^H-A_0$, and $L,L'$ range over the hyperedges $L(a)$ with $a\in A^H-A'_0$.
Recall that $|A^H|,|B^{\bar H}|\geq\sigma>0$.

We first show that $B'_L\neq B^{\bar H}$.
If $B'_L=B^{\bar H}$, then $|A'_L|+|B^{\bar H}|\leq\sigma$.
Since $A'_L\neq\varnothing$ and $|B^{\bar H}|=|A^{\bar H}|+\sigma\geq\sigma$, this is a contradiction.

If $a\in A_0$, then $A-a+b$ is a basis for every $b\in B^{\bar H}$.
By assumption, $B-b+a$ is not a basis for any such $b$.
Since $B^{\bar H}\neq\varnothing$, the hyperedge $L(a)$ is defined and $B'_{L(a)}=B^{\bar H}$, a contradiction.
Hence $A_0=\varnothing$.

We next show that $B_U\neq B^{\bar H}$.
Each $B_U$ is nonempty by the definition of $U(a)$.
If $B_U=B^{\bar H}$ for some $U$, then there is no other block $A_{U'}$ with $U'\neq U$.
Since $A_0=\varnothing$, we have $A_U=A^H$.
The inequality $|A_U|+|B_U|\leq |A^H|+|A^{\bar H}|$ now implies $|B^{\bar H}|\leq |A^{\bar H}|$, contradicting $|B^{\bar H}|=|A^{\bar H}|+\sigma$.

If $a\in A'_0$, then $B-b+a$ is a basis for every $b\in B^{\bar H}$.
By assumption, $A-a+b$ is not a basis for any such $b$.
Thus $U(a)$ is defined and $B_{U(a)}=B^{\bar H}$, again a contradiction.
Hence $A'_0=\varnothing$.

Fix $U,L$ such that $A_U\cap A'_L\neq\varnothing$, and choose $a\in A_U\cap A'_L$.
Since there is no $b\in B^{\bar H}$ such that both $A-a+b$ and $B-b+a$ are bases, every $b\in B^{\bar H}$ belongs to at least one of $B_U,B'_L$.
Therefore, $B_U\cup B'_L=B^{\bar H}$.

Suppose that $A_U$ intersects both $A'_L$ and $A'_{L'}$, where $L\neq L'$.
Then $B^{\bar H}-B_U\subseteq B'_L\cap B'_{L'}=\varnothing$, contradicting $B_U\neq B^{\bar H}$.
Similarly, if $A'_L$ intersects both $A_U$ and $A_{U'}$, where $U\neq U'$, then $B^{\bar H}-B'_L\subseteq B_U\cap B_{U'}=\varnothing$, contradicting $B'_L\neq B^{\bar H}$.  
Since $\mathcal A$ and $\mathcal A'$ are partitions of $A^H$, each block intersects exactly one block of the other partition.
If $A_U\cap A'_L\neq\varnothing$, then $A_U = A'_L$. 
Hence $\mathcal A=\mathcal A'$.

Suppose that $\mathcal A$ contains two distinct blocks, say $A_U=A'_L$ and $A_{U'}=A'_{L'}$, where $U\neq U'$ and $L\neq L'$.
Since $B_U\cup B'_L=B^{\bar H}$ and $B_{U'}\cup B'_{L'}=B^{\bar H}$, we have
\[
B^{\bar H}-(B_U\cup B_{U'})
\subseteq B'_L\cap B'_{L'}=\varnothing.
\]
Hence $B^{\bar H}=B_U\cup B_{U'}$.
If there is a third block $A_{U''}$ in  $\mathcal A$  for some hyperedge $U''\notin\{U,U'\}$, then $B_{U''}$ is nonempty and disjoint from $B_U\cup B_{U'}=B^{\bar H}$, a contradiction.  
Thus $\mathcal A$ has at most two blocks. 

Suppose that $\mathcal A$ consists of a single block.
Then $A^H=A_U=A'_L$ for some hyperedges $U$ and $L$.
Since $|A^H|+|B'_L|\leq\sigma$ and $|A^H|=|B^H|+\sigma$, we have $B^H=\varnothing$ and $B'_L=\varnothing$.
The equality $B_U\cup B'_L=B^{\bar H}$ implies $B_U=B^{\bar H}$, a contradiction.

Thus $\mathcal A$ has exactly two blocks, denoted by $A_1$ and $A_2$.
For each $i\in\{1,2\}$, there are hyperedges $U_i$ and $L_i$ such that $A_i=A_{U_i}=A'_{L_i}$.
Let $B_i=B_{U_i}$ for $i=1,2$.
Then $U_1\neq U_2$, $L_1\neq L_2$, $A^H=A_1\cup A_2$, $A_1\cap A_2=\varnothing$, $B^{\bar H}=B_1\cup B_2$, and $B_1\cap B_2=\varnothing$.

Since $B_1\cup B'_{L_1}=B^{\bar H}$ and $B_1\cap B_2=\varnothing$, we have $B_2\subseteq B'_{L_1}$.
Conversely, $B_2\cup B'_{L_2}=B^{\bar H}$ and $B'_{L_1}\cap B'_{L_2}=\varnothing$ imply $B'_{L_1}\subseteq B_2$.
Hence $B'_{L_1}=B_2$.
Similarly, $B'_{L_2}=B_1$.

Applying $|A'_L|+|B'_L|\leq\sigma$ to $L_1$ and $L_2$, we obtain $|A_1|+|B_2|\leq\sigma$ and $|A_2|+|B_1|\leq\sigma$.
Adding these inequalities yields
\[
|A^H|+|B^{\bar H}|\leq2\sigma.
\]
Since $|A^H|=|B^H|+\sigma$ and $|B^{\bar H}|=|A^{\bar H}|+\sigma$, we have $A^{\bar H}=B^H=\varnothing$.

Choose $b\in B^{\bar H}$, which is possible since $|B^{\bar H}|=\sigma>0$.
By the symmetric exchange property, there exists $a\in A-B=A^H$ such that both $A-a+b$ and $B-b+a$ are bases of $M$, contradicting the assumption.
\end{proof}

\begin{lem}\label{lem:three-exchanges}
Let $M$ be an elementary split matroid, let $(A,X_1,\ldots,X_t)$ be a basis sequence of $M$, and let $\nu=\one_{X_1}+\cdots+\one_{X_t}$. Let \(e\in A\) and \(f\in E-A\), and suppose that \(A'=A-e+f\in\mathcal B(M)\) and \(\nu'=\nu+\one_e-\one_f\in\mathcal B_t(M)\). Then $(A,X_1,\ldots,X_t)$ can be transformed by at most three symmetric exchanges into a basis sequence $(A',X'_1,\ldots,X'_t)$ such that $\one_{X'_1}+\cdots+\one_{X'_t}=\nu'$.
\end{lem}

\begin{proof}
Let $M=(E,\cB)$ be an elementary split matroid with hypergraph representation $\cH=\{H_1,\ldots,H_m\}$ and associated integers $r,r_1,\ldots,r_m$. Since $\nu'_f=\nu_f-1\geq0$, we have $\nu_f\geq1$. Hence there exists some basis in $\{X_1,\ldots,X_t\}$ that contains $f$.

Suppose that there is a basis $R$ with $e\notin R$ and $f\in R$ in $\{X_1,\ldots,X_t\}$. 
If $R=X_i$ and $R-f+e\in\cB(M)$, define $X'_i=R-f+e$ and $X'_j=X_j$ for $j\neq i$,  then $(A,X_1,\ldots,X_t)$ is transformed by one symmetric exchange into $(A',X'_1,\ldots,X'_t)$, where $\one_{X'_1}+\cdots+\one_{X'_t}=\nu'$.
Otherwise, there is a hyperedge $H$ such that $|R\cap H|=r_H$, $f\notin H$, and $e\in H$.
Since $\nu(H)+1=\nu'(H)\leq tr_H$, we have $\nu(H)\leq tr_H-1$.
As $R$ is $H$-tight, there is another basis $S$ among $X_1,\ldots,X_t$ satisfying $|S\cap H|\leq r_H-1$.
By Lemma~\ref{lem:tight-slack-exchange}, there are $g\in(R-S)\cap H$ and $c\in(S-R)-H$ such that $R'=R-g+c$ and $S'=S-c+g$ are bases.
Since $f\notin H$ and $e\in H-R$, we have $f\in R'$ and $e\notin R'$.
Moreover, $R'-f+e$ is $H$-tight and hence is a basis.
After the exchange between $R$ and $S$, exchange $e$ and $f$ between $A$ and $R'$.
This uses two symmetric exchanges.

It remains to consider the case in which every basis of $\{X_1,\ldots,X_t\}$ containing $f$ also contains $e$. Since $\nu'_e=\nu_e+1\leq t$, there is a basis $S$ in $\{X_1,\ldots,X_t\}$ containing neither $e$ nor $f$. Choose a basis $R$ containing $e$ and $f$ in $\{X_1,\ldots,X_t\}$. By the symmetric exchange property, there exists $c\in S-R$ such that both $R-f+c$ and $S-c+f$ are bases. Then $S-c+f$ is a basis containing $f$ but not $e$. By the previous case, we can exchange $e$ and $f$ between $A$ and $S-c+f$ using at most two symmetric exchanges. Therefore the total number of symmetric exchanges is at most three. 
\end{proof}

\section{Proof of Theorem~\ref{thm:main}}\label{sec:main-proof}

We first prove the result for elementary split matroids.

\begin{thm}\label{thm:elementary-distance}
Let $M=(E,\cB)$ be a rank-$r$ elementary split matroid and let $\cX,\cY$ be compatible basis sequences of length $k\geq2$. Then there exists an exchange sequence from $\cX$ to $\cY$ of length at most
\[
r+3(k-2)(r+1).
\]
Furthermore, such a sequence can be determined in polynomial time.
\end{thm}

\begin{proof}
We proceed by induction on $k$. For $k=2$, the theorem follows from Theorem~\ref{thm:basis-pair}. Assume that $k\geq3$ and write $\cX=(X_1,\ldots,X_k)$ and $\cY=(Y_1,\ldots,Y_k)$.
Let $\mu=\sum_{i=1}^k\one_{X_i}=\sum_{i=1}^k\one_{Y_i}$. Let $F=\{e\in E:\mu_e=k\}$ and $Z=\{e\in E:\mu_e=0\}$. We may assume that $F=Z=\varnothing$. Hence $1\leq\mu_e\leq k-1$ for every $e\in E$. Let $t=k-1$.

Both $X_1$ and $Y_1$ belong to $\cF_t(M,\mu)$. By Lemma~\ref{thm:first-basis-distance}, there exists a sequence $A^0,A^1,\ldots,A^q$ in $\cF_t(M,\mu)$ such that $A^0=X_1$, $A^q=Y_1$, and $|A^{j-1}\triangle A^j|=2$ for every $j\in[q]$. For each $j\in[q]$, write $A^j=A^{j-1}-e_j+f_j$.  Since $A^{j-1},A^j\in\cF_t(M,\mu)$, both $\mu-\one_{A^{j-1}}$ and $\mu-\one_{A^j}$ belong to $\cB_t(M)$. Starting from $\mu-\one_{A^0}=\sum_{i=2}^k\one_{X_i}$, Lemma~\ref{lem:three-exchanges} can therefore be applied for $j\in [q]$. After at most $3(r+1)$ symmetric exchanges, we obtain a basis sequence $(Y_1,Z_2,\ldots,Z_k)$ with $\sum_{i=2}^k\one_{Z_i}=\mu-\one_{Y_1}=\sum_{i=2}^k\one_{Y_i}$. Hence $(Z_2,\ldots,Z_k)$ and $(Y_2,\ldots,Y_k)$ are compatible. The induction hypothesis, applied to $(Z_2,\ldots,Z_k)$ and $(Y_2,\ldots,Y_k)$, gives an exchange sequence using at most $r+3(k-3)(r+1)$ exchanges. The total length is at most
\[
3(r+1)+r+3(k-3)(r+1)
=r+3(k-2)(r+1).
\]

By Lemma~\ref{thm:first-basis-distance}, the sequence $A^0,\ldots,A^q$ can be found in polynomial time. For each $j\in[q]$, the sequence of at most three symmetric exchanges given by Lemma~\ref{lem:three-exchanges} can be found by enumerating all sequences of at most three possible symmetric exchanges and checking whether the resulting sets are bases. Since $k$ decreases by one at each inductive step, the procedure is repeated at most $k-2$ times. This yields a polynomial-time algorithm for constructing an exchange sequence of length at most $r+3(k-2)(r+1)$.
\end{proof}

\begin{proof}[Proof of Theorem~\ref{thm:main}]
For $k=2$, the result follows from Theorem~\ref{thm:basis-pair}. Assume that $k\geq3$. By Propositions~\ref{prop:split-structure}\ref{it:split-structure-components} and~\ref{prop:elementary-split-properties}, $M$ is the direct sum of uniform matroids and at most one non-uniform elementary split matroid $M_0$. It suffices to consider each connected component separately.

If $M_0$ does not exist, then there is a sequence of at most $kr\leq r+3(k-2)(r+1)$ exchanges by Theorem~\ref{lem:uniform-distance}. Otherwise, let $r_0$ be the rank of $M_0$. By Theorem~\ref{thm:elementary-distance} and Theorem~\ref{lem:uniform-distance}, there is a sequence of at most $r_0+3(k-2)(r_0+1)+k(r-r_0)$ exchanges, which equals $r+3(k-2)(r+1)-(2k-5)(r-r_0)$ and is therefore at most $r+3(k-2)(r+1)$.

For the algorithmic statement, first determine the connected components of $M$. For each component, apply the construction for uniform matroids and check the proposed exchanges using the independence oracle. If the above construction does not yield a valid exchange sequence for a component, we instead apply Theorem~\ref{thm:elementary-distance} to that component. By Proposition~\ref{prop:split-structure}\ref{it:split-structure-components}, this occurs for at most one component. Hence the procedure runs in polynomial time.
\end{proof}

\section{Conclusion}\label{sec:conclusion}
In this paper, we studied the exchange distance of compatible basis sequences in split matroids. We proved that for basis sequences of length $k\geq2$ in a rank-$r$ split matroid, the exchange distance is at most $r+3(k-2)(r+1)$, and that an exchange sequence satisfying this bound can be found in polynomial time. For $k=2$, B\'erczi and Schwarcz~\cite{BercziSchwarcz2024} obtained the sharper bound $\min\{r,r-|X_1\cap Y_1|+1\}$ and gave a polynomial-time algorithm for finding a shortest exchange sequence. We close the paper with two open problems:
\begin{enumerate}\itemsep0em
    \item What is the best possible upper bound on the exchange distance of compatible basis sequences of length $k$ in split matroids?

    \item Is there a polynomial-time algorithm that finds a shortest exchange sequence between two compatible basis sequences in a split matroid?
\end{enumerate}

\medskip
\paragraph{Acknowledgement.}

An earlier version of this paper was submitted for publication in October 2026.
After completing this work, we became aware of a preprint by Ercan~\cite{Ercan2026}, who independently proved White's conjecture for split matroids.
Our proof uses different arguments and yields an $O(kr)$ upper bound on the exchange distance, whereas the bound obtained in~\cite{Ercan2026} is $O_r(k)$.

\bibliographystyle{abbrv}
\bibliography{ref}

@article{BercziEtAl2022,
  title={Hypergraph characterization of split matroids},
  author={B{\'e}rczi, Krist{\'o}f and Kir{\'a}ly, Tam{\'a}s and Schwarcz, Tam{\'a}s and Yamaguchi, Yutaro and Yokoi, Yu},
  journal={Journal of Combinatorial Theory, Series A},
  volume={194},
  pages={105697},
  year={2023},
  publisher={Elsevier}
}

@article{BercziSchwarcz2024,
  author  = {Krist{\'o}f B{\'e}rczi and Tam{\'a}s Schwarcz},
  title   = {Exchange distance of basis pairs in split matroids},
  journal = {SIAM Journal on Discrete Mathematics},
  volume  = {38},
  number  = {1},
  pages   = {132--147},
  year    = {2024}
}

@article{JoswigSchroter2017,
  author  = {Michael Joswig and Benjamin Schr{\"o}ter},
  title   = {Matroids from hypersimplex splits},
  journal = {Journal of Combinatorial Theory, Series A},
  volume  = {151},
  pages   = {254--284},
  year    = {2017}
}

@book{Oxley2011,
  author    = {James Oxley},
  title     = {Matroid Theory},
  series    = {Oxford Graduate Texts in Mathematics},
  volume    = {21},
  publisher = {Oxford University Press},
  address   = {Oxford},
  edition   = {Second},
  year      = {2011}
}

@article{White1980,
  author  = {Neil L. White},
  title   = {A unique exchange property for bases},
  journal = {Linear Algebra and its Applications},
  volume  = {31},
  pages   = {81--91},
  year    = {1980}
}

@article{Blasiak2008,
  author  = {Jonah Blasiak},
  title   = {The toric ideal of a graphic matroid is generated by quadrics},
  journal = {Combinatorica},
  volume  = {28},
  number  = {3},
  pages   = {283--297},
  year    = {2008}
}

@article{Kashiwabara2010,
  author  = {Kenji Kashiwabara},
  title   = {The toric ideal of a matroid of rank 3 is generated by quadrics},
  journal = {The Electronic Journal of Combinatorics},
  volume  = {17},
  number  = {1},
  pages   = {R28},
  year    = {2010}
}

@article{Schweig2011,
  author  = {Jay Schweig},
  title   = {Toric ideals of lattice path matroids and polymatroids},
  journal = {Journal of Pure and Applied Algebra},
  volume  = {215},
  number  = {11},
  pages   = {2660--2665},
  year    = {2011}
}

@article{LasonMichalek2014,
  author  = {Micha{\l} Laso{\'n} and Mateusz Micha{\l}ek},
  title   = {On the toric ideal of a matroid},
  journal = {Advances in Mathematics},
  volume  = {259},
  pages   = {1--12},
  year    = {2014}
}

@article{YuYuen2025,
  author  = {Yu-Chuan Yu and Chi Ho Yuen},
  title   = {White's conjecture for paving matroids},
  journal = {arXiv preprint arXiv:2510.04163},
  year    = {2025}
}

@article{BercziMatravolgyiSchwarcz2026,
  author  = {Krist{\'o}f B{\'e}rczi and Bence M{\'a}trav{\"o}lgyi and Tam{\'a}s Schwarcz},
  title   = {Reconfiguration of basis pairs in regular matroids},
  journal = {Journal of Combinatorial Theory, Series B},
  volume  = {177},
  pages   = {105--142},
  year    = {2026},
  doi     = {10.1016/j.jctb.2025.10.009}
}

@article{Larson2026,
  author  = {Matt Larson},
  title   = {Counterexamples to two conjectures about matroids},
  journal = {arXiv preprint arXiv:2607.02208},
  year    = {2026}
}

@article{Gabow1976,
  author  = {Harold N. Gabow},
  title   = {Decomposing symmetric exchanges in matroid bases},
  journal = {Mathematical Programming},
  volume  = {10},
  pages   = {271--276},
  year    = {1976},
  doi     = {10.1007/BF01580672}
}

@article{FeketeSzabo2011,
  author  = {Zsolt Fekete and J{\'a}cint Szab{\'o}},
  title   = {Equitable partitions into spanning trees in a graph},
  journal = {The Electronic Journal of Combinatorics},
  volume  = {18},
  number  = {1},
  pages   = {P221},
  year    = {2011},
  doi     = {10.37236/708}
}

@article{AkramiLiuRajVegh2026,
  author  = {Hannaneh Akrami and Siyue Liu and Roshan Raj and L{\'a}szl{\'o} A. V{\'e}gh},
  title   = {Matroids are equitable},
  journal = {Combinatorica},
  volume  = {46},
  pages   = {22},
  year    = {2026},
  doi     = {10.1007/s00493-026-00217-y}
}

@article{BercziLiuReisTarnawski2026,
      title={Weighted Equitability and Matroid-Constrained Discrepancy}, 
      author={Kristóf Bérczi and Siyue Liu and Victor Reis and Jakub Tarnawski},
      year={2026},
    journal = {arXiv preprint arXiv:2608.13983},
}

@article{edmonds1964minimum,
  title={Minimum Partition of a Matroid Into Independent Subsets},
  author={Edmonds, Jack},
  journal={Journal of Research of the National Bureau of Standards: Mathematics and mathematical physics. B},
  volume = {69B},
  pages  = {67--72},
  year   = {1965},
  publisher={The Bureau}
}

@article{oki2026generalizingmultipleexchangeproperty,
      title={Generalizing the Multiple Exchange Property for Matroid Bases}, 
      author={Taihei Oki and Tamás Schwarcz},
      year={2026},
      journal = {arXiv preprint arXiv: 2511.16021},
}

@misc{EgresOpenEquitability,
  author       = {{Egres Open}},
  title        = {Equitability of matroids},
  howpublished = {\url{https://lemon.cs.elte.hu/egres/open/Equitability_of_matroids}},
  note         = {Accessed: 2025-06-04}
}

@article{Bonin2013,
  title={Basis-exchange properties of sparse paving matroids},
  author={Bonin, Joseph E},
  journal={Advances in Applied Mathematics},
  volume={50},
  number={1},
  pages={6--15},
  year={2013},
  publisher={Elsevier}
}

@article{McGuinness2020,
  title={Frame matroids, toric ideals, and a conjecture of White},
  author={McGuinness, Sean},
  journal={Advances in Applied Mathematics},
  volume={118},
  pages={102042},
  year={2020},
  publisher={Elsevier}
}

@article{Ercan2026,
  author  = {Ercan, Eren},
  title   = {White's conjecture, exchange defects and sharp
             {Gr{\"o}bner} bounds for matroids},
  journal = {arXiv preprint arXiv:2612.02473},
  year    = {2026}
}

\end{document}